\documentclass[preprint,11pt,numbers,nopreprintline]{elsarticle}
\usepackage{lmodern}

\usepackage{amsmath,amssymb,amsthm,mathtools}
\usepackage[margin=1in]{geometry}
\usepackage[colorlinks=true,linkcolor=blue,citecolor=blue,urlcolor=blue]{hyperref}
\usepackage{listings}
\theoremstyle{plain}
\newtheorem{theorem}{Theorem}[section]
\newtheorem{proposition}[theorem]{Proposition}

\newtheorem{corollary}[theorem]{Corollary}

\theoremstyle{definition}

\newtheorem{remark}[theorem]{Remark}
\newtheorem{example}[theorem]{Example}

\numberwithin{equation}{section}

\newcommand{\FF}{\mathbb{F}}
\newcommand{\ZZ}{\mathbb{Z}}
\newcommand{\RRR}{\mathbb{R}}
\newcommand{\CC}{\mathbb{C}}
\newcommand{\Kx}{K^{\times}}
\newcommand{\Ftimes}{F^{\times}}
\DeclareMathOperator{\Aut}{Aut}
\DeclareMathOperator{\Id}{Id}

\DeclareMathOperator{\Gal}{Gal}

\DeclareMathOperator{\Nm}{N}
\DeclareMathOperator{\Nrd}{Nrd}
\DeclareMathOperator{\Tr}{Tr}
\DeclareMathOperator{\supp}{supp}
\DeclareMathOperator{\wt}{wt}

\DeclareMathOperator{\charac}{char}
\DeclareMathOperator{\rank}{rank}
\DeclareMathOperator{\diag}{diag}
\DeclareMathOperator{\sgn}{sgn}

\newcommand{\cb}{\partial}
\newcommand{\sgr}{K^{\varepsilon}_{\alpha}G}
\newcommand{\Gbar}{\overline{G}}

\hypersetup{
  pdftitle={Matrix representations of crossed products and applications to twisted skew group codes},
  pdfauthor={Noureddine Snanou},
  pdfsubject={Regular representations, matrix components and the parameters of left ideal codes}
}

\begin{document}
\begin{frontmatter}
\title{Matrix representations of crossed products\\and applications to twisted skew group codes}
\author{Noureddine Snanou}
\ead{n.snanou@ump.ac.ma}
\affiliation{organization={Department of Mathematics, Faculty of Sciences, Mohammed First University},
  city={Oujda},country={Morocco}}

\begin{keyword}
Twisted skew group code \sep matrix representation \sep minimum distance \sep metacyclic group
\MSC[2020] Primary 94B05, 16S35 \sep Secondary 11T71
\end{keyword}

\begin{abstract}
In this work, we study the matrix of right multiplication in a crossed
product of a finite group over a field and its relation to twisted skew
group codes. We prove that its determinant is invariant under Hamming isometries and coincides with the reduced norm when the action is faithful. 
For certain actions of direct products of two cyclic groups and of split metacyclic groups on finite fields, we describe the corresponding crossed products as matrix rings over their centres and determine the possible code dimensions.
\end{abstract}

\end{frontmatter}

\section{Introduction and preliminaries}\label{intro}

Let $G$ be a finite group acting on a field $K$ via a group homomorphism
$\alpha\colon G\to\Aut(K)$, written $g\mapsto\alpha_g$.
Write $\Kx=K\setminus\{0\}$ for the multiplicative group of $K$.
A normalized $2$-cocycle for $\alpha$ is a map
$\varepsilon\colon G\times G\to\Kx$ with
$$
  \varepsilon(1,g)=\varepsilon(g,1)=1,\qquad
  \varepsilon(g,h)\varepsilon(gh,k)=\alpha_g(\varepsilon(h,k))\,\varepsilon(g,hk)
$$
for all $g,h,k\in G$.

For a map $\delta\colon G\to\Kx$ with $\delta(1)=1$, the
$2$-coboundary $\cb\delta$ is defined by
$$
  (\cb\delta)(g,h)=\delta(g)\alpha_g(\delta(h))\delta(gh)^{-1}
  \qquad(g,h\in G).
$$
Two normalized $2$-cocycles $\varepsilon$ and $\varepsilon'$ for $\alpha$
are called cohomologous if $\varepsilon'=\varepsilon\cdot\cb\delta$ for some
such map $\delta$. The classes $[\varepsilon]$ of normalized $2$-cocycles
form the second cohomology group $H^2_\alpha(G,\Kx)$.

The crossed product $R=\sgr$ is the ring with left $K$-basis
$(u_g)_{g\in G}$, identity $u_1=1$ and multiplication
\begin{equation}\label{mult}
  (au_g)(cu_h)=a\,\alpha_g(c)\,\varepsilon(g,h)\,u_{gh}
\end{equation}
for all $a,c\in K$ and $g,h\in G$.

For $x=\sum_{g\in G}x_gu_g\in R$, put $\supp(x)=\{g\in G\mid x_g\neq 0\}$.
The Hamming weight of $x$ is $\wt(x)=|\supp(x)|$.
A twisted skew group code is a left ideal $C$ of $R$. Its length
is $n=|G|$, its dimension is $\dim_K C$, and if $C\neq0$, its minimum
distance is $d(C)=\min_{0\ne x\in C}\wt(x)$.

Put $N=\ker\alpha$, $\Gbar=G/N$ and
$F=K^G=\{a\in K\mid\alpha_g(a)=a\text{ for all }g\in G\}$.
By Artin's fixed field theorem, $K/F$ is a finite Galois extension with
$\Gal(K/F)\cong\Gbar$. We write $\Nm_{K/F}\colon\Kx\to\Ftimes$ for
the norm map and set $\Nm_{K/F}(0)=0$.

For finite $K$, Duarte et al.~\cite{DPM} call a left ideal of $R$ a left crossed product code.
Behajaina et al. define twisted skew group codes under the assumption that $\varepsilon$ takes
values in $\Ftimes$~\cite[Definition~2.1 and equation~(1)]{BBCW}. Throughout this paper, we use this term for a left ideal of
$K^\varepsilon_\alpha G$, where $\varepsilon$ is any normalized $2$-cocycle for $\alpha$.

For $x\in R$, right multiplication $z\mapsto zx$ is $K$-linear.
We use row vectors, so the row indexed by $g$ in the matrix of this
map is the coordinate vector of $u_gx$. Thus the rows spans the code $Rx$.
Hurley gave a matrix representation of
group rings and a criterion for units \cite[Theorems~1 and~2]{Hurley}. The construction extends to
skew group rings \cite{DSY} and to twisted group algebras over finite fields
\cite[Theorem~2.2]{MKON}. In a crossed product, replacing $x$ by $cx$ with
$c\in K$ multiplies the row indexed by $g$ by $\alpha_g(c)$. We show
that the determinant lies in $F$ and is invariant under Hamming isometries.
For faithful actions it equals the reduced norm
(Theorems~\ref{matrix} and~\ref{det}).

If $\alpha$ is faithful, the crossed product is
isomorphic to a full matrix algebra over $F$ if and only if $[\varepsilon]=1$ \cite[Corollary~29.8]{Rei}.
Every inner automorphism of $K$ is the identity, so a faithful action
on $K$ is outer. For $\varepsilon=1$, the theorem of Azumaya and Nakayama
\cite[Theorem~2.7(3)]{Mont} give $K_\alpha G\cong M_{|G|}(F)$.
El Badry et al.\ proved that if $K$ is finite and $N$ is abelian, then
$K_\alpha G\cong M_{[G:N]}(Z(K_\alpha G))$ \cite[Theorem~9]{EHMmatrix},
where $Z$ denotes the centre. For $A=C_n\times C_m$ with $C_n$ acting
faithfully and $C_m$ acting trivially, we consider arbitrary normalized
$2$-cocycles. When $K$ is finite, Theorem~\ref{abelian}
describes the codes of $R_A(\lambda,\mu)$ by submodules of
$(F[Y]/(Y^m-\mu))^n$, where $\lambda,\mu\in\Ftimes$ are the parameters
of the two cyclic factors.

Vedenev decomposes ordinary split metacyclic group
algebras over finite fields when the characteristic does not divide the
order of the normal cyclic factor \cite[Theorem~1]{Ved}.
Here $G=C_m\rtimes C_n$ and $C_m$ is the kernel of the action on
$K=\FF_{q^n}$. For every pair $(\mu,\kappa)$ satisfying \eqref{P},
we describe the centre $T$ and obtain $R_G(\mu,\kappa)\cong M_n(T)$,
even when $\charac K\mid m$. If $\charac K\nmid m$,
the cycles of a permutation of the roots of $Y^m-\mu$ determine the
simple components and the code dimensions. If a generator of the quotient
acts by the $q$-th power on both $C_m$ and $K$, then ring isomorphism
and Hamming isometry give the same classes (Theorem~\ref{meta}).
Duarte studies twisted dihedral algebras
with trivial coefficient action \cite{DuarteD}. Example~\ref{d8} compares minimum distances
for the three classes of $D_8$ acting nontrivially on $\FF_9$
(Table~\ref{d8codes}).

For each $t\in G$ put $R_t=Ku_t$. By \eqref{mult},
$R=\bigoplus_{t\in G}R_t$, $R_sR_t=R_{st}$ and $R_1=K$.
The spaces $R_t$ are the homogeneous components of $R$. An element is
homogeneous if it belongs to some $R_t$. For $0\ne x\in R_t$ we write
$\deg(x)=t$ and call $x$ a lift of $t$. We assign no degree to $0$.
A word of weight $1$ has degree $t$ precisely when its support is $\{t\}$.

Let $\beta\colon H\to\Aut(K)$ be a second action and let $\varepsilon'$ be
a normalized $2$-cocycle for $\beta$. A Hamming isometry $\varphi\colon K^\varepsilon_\alpha G\to K^{\varepsilon'}_{\beta}H$ is a weight-preserving ring
isomorphism fixing $K$ pointwise. By \cite[Lemma~3.2]{GR}, we have
\begin{equation}\label{isom}
 \varphi(u_g)=\delta(g)\,\widetilde u_{\psi(g)}\qquad(g\in G),
\end{equation}
where $(\widetilde u_h)_{h\in H}$ is the basis of $K^{\varepsilon'}_\beta H$,
$\psi\colon G\to H$ is a group isomorphism with $\beta\circ\psi=\alpha$, and
$\delta\colon G\to\Kx$ satisfies $\delta(1)=1$.
Write $(\psi^*\varepsilon')(g,h)=\varepsilon'(\psi(g),\psi(h))$.
Comparing $\varphi(u_gu_h)$ with $\varphi(u_g)\varphi(u_h)$ gives
$\varepsilon=(\psi^*\varepsilon')\cdot\cb\delta$, so
$[\varepsilon]=\psi^*[\varepsilon']$.
By \eqref{isom}, $\deg(\varphi(x))=\psi(\deg(x))$ for every nonzero
homogeneous $x$. The map $\varphi$ permutes coordinates and multiplies them by
nonzero scalars. Thus $C$ and $\varphi(C)$ are monomially equivalent.
Write $E_{ij}$ for matrix units and $I_n$ for the identity matrix.

This paper is organized as follows. Section~\ref{regular} studies the regular matrix and its determinant.
In Section~\ref{twofactors} we describe the codes for $C_n\times C_m$
and count them in the semisimple case. For split metacyclic groups,
Section~\ref{metageneral} considers cocycles obtained from the cyclic
quotient over arbitrary fields. Section~\ref{metafinite} investigates
all cocycles over finite fields when $C_m=\ker\alpha$.
\ref{gap} gives the GAP program for Examples~\ref{f9count} and~\ref{d8}.

\section{The regular matrix and its determinant}\label{regular}

\subsection{Right multiplication in homogeneous coordinates}

Let $n=|G|$ and fix an enumeration
$G=\{g_1,\dots,g_n\}$. For $x\in R$ define $\sigma_\varepsilon(x)\in M_n(K)$ by
\begin{equation}\label{sigma}
  \sigma_\varepsilon(x)_{ij}=\alpha_{g_i}\bigl(x_{g_i^{-1}g_j}\bigr)\,
  \varepsilon\bigl(g_i,g_i^{-1}g_j\bigr)\qquad (1\le i,j\le n).
\end{equation}
For the trivial action $\alpha=1$ and finite $K$ this is the matrix in \cite{MKON}, and for $\alpha=1$
and $\varepsilon=1$ it is the matrix of \cite[Theorem~1]{Hurley}. For $c\in K$ and
$\delta\colon G\to\Kx$ put
$$
  D(c)=\diag\bigl(\alpha_{g_1}(c),\dots,\alpha_{g_n}(c)\bigr),\qquad
  D_\delta=\diag\bigl(\delta(g_1),\dots,\delta(g_n)\bigr).
$$

For $z\in R$ we write
$[z]=(z_{g_1},\dots,z_{g_n})\in K^n$ for the coordinate row vector of $z$. The map $z\mapsto[z]$ is additive, and $[cz]=c[z]$ for
$c\in K$, because $c(z_gu_g)=(cz_g)u_g$. Let $g,k\in G$ and $x\in R$. By
\eqref{mult}, $u_g(x_hu_h)=\alpha_g(x_h)\varepsilon(g,h)u_{gh}$, and $gh=k$ means
$h=g^{-1}k$. Hence the coordinate of $u_gx$ at $k$ is
\begin{equation}\label{translate}
  (u_gx)_k=\alpha_g\bigl(x_{g^{-1}k}\bigr)\,\varepsilon\bigl(g,g^{-1}k\bigr).
\end{equation}
As $\alpha_g$ is injective and $\varepsilon$ takes nonzero values, this gives
$\supp(u_gx)=g\,\supp(x)$.

\begin{theorem}\label{matrix}
Let $R=\sgr$.
\begin{enumerate}[(i)]
\item The $i$-th row of $\sigma_\varepsilon(x)$ is the coordinate vector of
$u_{g_i}x$. Hence the rows of $\sigma_\varepsilon(x)$ span the code $Rx$, and
$\rank_K\sigma_\varepsilon(x)=\dim_K(Rx)$.
\item The map $\sigma_\varepsilon\colon R\to M_n(K)$ is an injective
homomorphism of unital rings with $\sigma_\varepsilon(c)=D(c)$ for $c\in K$. In
particular $\sigma_\varepsilon(cx)=D(c)\sigma_\varepsilon(x)$, the map $\sigma_\varepsilon$ is
$F$-linear, and it is $K$-linear if and only if $\alpha=1$.
\item An element $x\in R$ is a unit if and only if
$\det\sigma_\varepsilon(x)\neq 0$.
\item Let $\varphi\colon K^\varepsilon_\alpha G\to
K^{\varepsilon'}_{\beta}H$ be a Hamming isometry as in \eqref{isom}. Order $H$ as
$\psi(g_1),\dots,\psi(g_n)$. Then
$$
  \sigma_{\varepsilon'}(\varphi(x))=D_\delta^{-1}\,\sigma_\varepsilon(x)\,D_\delta
  \qquad (x\in R).
$$
In particular, if $\varepsilon'=\varepsilon\cdot\cb\delta$, then the map
$\varphi_\delta\colon K^{\varepsilon'}_\alpha G\to K^\varepsilon_\alpha G$,
$\widetilde u_g\mapsto\delta(g)u_g$, is a Hamming isometry and
$\sigma_{\varepsilon'}(y)=D_\delta\,\sigma_\varepsilon(\varphi_\delta(y))\,D_\delta^{-1}$.
\end{enumerate}
\end{theorem}

\begin{proof}
\begin{enumerate}[(i)]
\item By \eqref{translate} with $g=g_i$ and $k=g_j$, the coordinate of
$u_{g_i}x$ at $g_j$ is $\alpha_{g_i}(x_{g_i^{-1}g_j})\varepsilon(g_i,g_i^{-1}g_j)$, which
is $\sigma_\varepsilon(x)_{ij}$. So the $i$-th row of $\sigma_\varepsilon(x)$ is
$[u_{g_i}x]$. Every element of $R$ has the form $\sum_ic_iu_{g_i}$ with
$c_i\in K$, and $(\sum_ic_iu_{g_i})x=\sum_ic_i(u_{g_i}x)$. Hence $Rx$ is the
$K$-span of $u_{g_1}x,\dots,u_{g_n}x$. Taking coordinate vectors, $Rx$ coresponds
to the row space of $\sigma_\varepsilon(x)$, and $\dim_K(Rx)=\rank_K\sigma_\varepsilon(x)$.
\item Let $x,y\in R$. By (i), $u_{g_i}x=\sum_{j=1}^n\sigma_\varepsilon(x)_{ij}u_{g_j}$.
We multiply this equality on the right by $y$ and take coordinate vectors. As
$z\mapsto[z]$ is additive and $[cz]=c[z]$ for $c\in K$, we get
$$
  [u_{g_i}xy]=\sum_{j=1}^n\sigma_\varepsilon(x)_{ij}\,[u_{g_j}y].
$$
By (i), the left side is the $i$-th row of $\sigma_\varepsilon(xy)$, and $[u_{g_j}y]$ is
the $j$-th row of $\sigma_\varepsilon(y)$. So the right side is the $i$-th row of
$\sigma_\varepsilon(x)\sigma_\varepsilon(y)$, and $\sigma_\varepsilon(xy)=\sigma_\varepsilon(x)\sigma_\varepsilon(y)$.
Each entry of $\sigma_\varepsilon(x)$ is additive in $x$, so $\sigma_\varepsilon$ is
additive. Since $u_{g_i}\cdot 1=u_{g_i}$, we have $\sigma_\varepsilon(1)=I_n$. If
$g_i=1$, the $i$-th row of $\sigma_\varepsilon(x)$ is $[x]$, so $\sigma_\varepsilon(x)=0$
implies $x=0$, and $\sigma_\varepsilon$ is injective. For $c\in K$ we have
$u_{g_i}c=\alpha_{g_i}(c)u_{g_i}$, so the $i$-th row of $\sigma_\varepsilon(c)$ is
$\alpha_{g_i}(c)$ times the $i$-th unit vector, that is $\sigma_\varepsilon(c)=D(c)$.
Hence $\sigma_\varepsilon(cx)=\sigma_\varepsilon(c)\sigma_\varepsilon(x)=D(c)\sigma_\varepsilon(x)$. If
$c\in F$, then $D(c)=cI_n$ and $\sigma_\varepsilon(cx)=c\,\sigma_\varepsilon(x)$, so
$\sigma_\varepsilon$ is $F$-linear. Finally, $\sigma_\varepsilon$ is $K$-linear if and only
if $D(c)=cI_n$ for all $c\in K$, that is $\alpha_g(c)=c$ for all $g\in G$ and
$c\in K$, which means $\alpha=1$.
\item $(\Rightarrow)$ If $x$ is a unit, then (ii) gives
$\sigma_\varepsilon(x)\sigma_\varepsilon(x^{-1})=\sigma_\varepsilon(1)=I_n$, so
$\det\sigma_\varepsilon(x)\neq0$.

$(\Leftarrow)$ For $y\in R$ we have $yx=\sum_iy_{g_i}u_{g_i}x$, so by (i)
\begin{equation}\label{rightmult}
  [yx]=\sum_{i=1}^ny_{g_i}[u_{g_i}x]=[y]\,\sigma_\varepsilon(x).
\end{equation}
Suppose that $\det\sigma_\varepsilon(x)\neq 0$. By \eqref{rightmult}, the map
$\rho_x\colon R\to R$, $y\mapsto yx$, corresponds in coordinates to the bijective
map $[y]\mapsto[y]\sigma_\varepsilon(x)$ of $K^n$. So $\rho_x$ is bijective, and there
is $y\in R$ with $yx=1$. Then $\rho_x(xy-1)=x(yx)-x=0$, and the injectivity of
$\rho_x$ gives $xy=1$. Hence $x$ is a unit with inverse $y$.
\item Since $\varphi$ is additive, fixes $K$ pointwise and satisfies
\eqref{isom}, we have
$$
  \varphi(z)=\sum_{k=1}^nz_{g_k}\,\delta(g_k)\,\widetilde u_{\psi(g_k)}
  \qquad (z\in R).
$$
So, relative to the enumeration $\psi(g_1),\dots,\psi(g_n)$ of $H$, the
coordinate vector of $\varphi(z)$ is $[z]D_\delta$. Also
$\widetilde u_{\psi(g_i)}=\varphi\bigl(\delta(g_i)^{-1}u_{g_i}\bigr)$, hence
$$
  \widetilde u_{\psi(g_i)}\,\varphi(x)=\varphi\bigl(\delta(g_i)^{-1}u_{g_i}x\bigr)
  =\delta(g_i)^{-1}\varphi(u_{g_i}x).
$$
By (i) for $K^{\varepsilon'}_{\beta}H$, the $i$-th row of $\sigma_{\varepsilon'}(\varphi(x))$ is
the coordinate vector of $\widetilde u_{\psi(g_i)}\varphi(x)$, that is
$\delta(g_i)^{-1}[u_{g_i}x]D_\delta$. This is the $i$-th row of
$D_\delta^{-1}\sigma_\varepsilon(x)D_\delta$, which proves the formula.

Now let $\varepsilon'=\varepsilon\cdot\cb\delta$, and let $(\widetilde u_g)_{g\in G}$ be the
basis of $K^{\varepsilon'}_\alpha G$. Put $w_g=\delta(g)u_g\in K^\varepsilon_\alpha G$. By
\eqref{mult},
$$
  w_gw_k=\delta(g)\alpha_g(\delta(k))\varepsilon(g,k)\,u_{gk}
  =\delta(g)\alpha_g(\delta(k))\delta(gk)^{-1}\varepsilon(g,k)\,w_{gk}
  =\varepsilon'(g,k)\,w_{gk},
$$
and $w_gc=\alpha_g(c)w_g$ for $c\in K$. So the elements $w_g$ multiply as the
basis elements $\widetilde u_g$ of $K^{\varepsilon'}_\alpha G$, and the $K$-linear map
$\varphi_\delta$ with $\varphi_\delta(\widetilde u_g)=w_g$ is a ring homomorphism.
It is bijective, because $(w_g)_{g\in G}$ is a $K$-basis of $K^\varepsilon_\alpha G$,
it fixes $K$ pointwise, and it preserves the Hamming weight because
$\delta(g)\neq 0$. So $\varphi_\delta$ is a Hamming isometry of the form
\eqref{isom} with $\psi=\Id_G$. The first part, applied to $\varphi_\delta$, gives
$\sigma_\varepsilon(\varphi_\delta(y))=D_\delta^{-1}\sigma_{\varepsilon'}(y)D_\delta$, which is
the stated formula.

Conversely, let $\varepsilon'$ be any normalized cocycle for $\alpha$, and suppose that
a ring isomorphism $\Phi\colon K^{\varepsilon'}_\alpha G\to K^\varepsilon_\alpha G$ fixes $K$
pointwise and satisfies $\Phi(\widetilde u_g)=\delta(g)u_g$ for all $g\in G$, with
$\delta(g)\in\Kx$. Then $\delta(1)=1$, and applying $\Phi$ to
$\widetilde u_g\widetilde u_k=\varepsilon'(g,k)\widetilde u_{gk}$ gives
$\delta(g)\alpha_g(\delta(k))\varepsilon(g,k)=\varepsilon'(g,k)\delta(gk)$, that is
$\varepsilon'=\varepsilon\cdot\cb\delta$. So $[\varepsilon']=[\varepsilon]$.\qedhere
\end{enumerate}
\end{proof}

If $\alpha$ is nontrivial, no automorphism $\gamma\in\Aut(K)$ satisfies
$\sigma_\varepsilon(cx)=\gamma(c)\sigma_\varepsilon(x)$ for all $c\in K$ and $x\in R$.
Indeed, $x=1$ would give $D(c)=\gamma(c)I_n$, so $\alpha_g=\gamma$
for all $g\in G$, including $g=1$.

\subsection{The determinant and the reduced norm}

Let $A$ be a central simple $F$-algebra of dimension $d^2$.
Thus $Z(A)=F$ and the only two-sided ideals of $A$ are $0$ and $A$.
Choose a splitting field $L$ of $A$, that is, an extension of $F$ for which
there is an $L$-algebra isomorphism $\iota\colon A\otimes_F L\to M_d(L)$.
The \emph{reduced norm} of $a\in A$ is
$$
  \Nrd_{A/F}(a)=\det\bigl(\iota(a\otimes 1)\bigr).
$$
This determinant lies in $F$ and is independent of $L$ and $\iota$
\cite[Subsection~9a]{Rei}. For $A=M_d(F)$ it is the usual determinant.

\begin{theorem}\label{det}
For $x\in R$ put $\Delta_\varepsilon(x)=\det\sigma_\varepsilon(x)$.
\begin{enumerate}[(i)]
\item $\Delta_\varepsilon(x)\in F$ and $\Delta_\varepsilon(xy)=\Delta_\varepsilon(x)\Delta_\varepsilon(y)$
for all $x,y\in R$, and $\Delta_\varepsilon$ does not depend on the enumeration of
$G$. So $\Delta_\varepsilon$ restricts to a group homomorphism $R^\times\to\Ftimes$.
\item $\Delta_\varepsilon(c)=\Nm_{K/F}(c)^{|N|}$ for $c\in K$, and
$$
  \Delta_\varepsilon(u_g)=\sgn(\rho_g)\prod_{h\in G}\varepsilon(h,g)\qquad (g\in G),
$$
where $\rho_g$ is the permutation $h\mapsto hg$ of $G$.
\item If $\varphi\colon K^\varepsilon_\alpha G\to K^{\varepsilon'}_{\beta}H$ is a
Hamming isometry, then $\Delta_{\varepsilon'}\circ\varphi=\Delta_\varepsilon$.
\item If $\alpha$ is faithfull, then $\Delta_\varepsilon=\Nrd_{R/F}$,
the reduced norm of the central simple $F$-algebra $R$.
\item For $x\in R$, the determinant of the $F$-linear map $R\to R$,
$z\mapsto xz$, is $\Delta_\varepsilon(x)^{[K:F]}$.
\end{enumerate}
\end{theorem}

\begin{proof}
\begin{enumerate}[(i)]
\item Let $k\in G$, and let $\pi$ be the permutation of $\{1,\dots,n\}$
with $g_{\pi(i)}=kg_i$. Let $P$ be the permutation matrix with $P_{i,\pi(i)}=1$
for all $i$, so that $(PXP^{-1})_{ij}=X_{\pi(i),\pi(j)}$ for every $X\in M_n(K)$.
Put $D=\diag\bigl(\varepsilon(k,g_1),\dots,\varepsilon(k,g_n)\bigr)$. For $X\in M_n(K)$ let
$\alpha_k(X)$ be the matrix obtained by applying $\alpha_k$ to every entry of
$X$. As $\alpha_k$ is a field automorphism, $\det\alpha_k(X)=\alpha_k(\det X)$.

Let $1\le i,j\le n$ and $s=g_i^{-1}g_j$. Then $(kg_i)^{-1}(kg_j)=s$ and
$\alpha_{kg_i}=\alpha_k\circ\alpha_{g_i}$, so by \eqref{sigma}
$$
  \sigma_\varepsilon(x)_{\pi(i),\pi(j)}
  =\alpha_k\bigl(\alpha_{g_i}(x_s)\bigr)\,\varepsilon(kg_i,s).
$$
The cocycle identity for $(k,g_i,s)$ reads
$$
  \varepsilon(k,g_i)\,\varepsilon(kg_i,s)=\alpha_k\bigl(\varepsilon(g_i,s)\bigr)\,\varepsilon(k,g_j),
$$
since $g_is=g_j$. We substitute the value of $\varepsilon(kg_i,s)$ given by this
identity and get
$$
  \sigma_\varepsilon(x)_{\pi(i),\pi(j)}
  =\varepsilon(k,g_i)^{-1}\,\alpha_k\bigl(\alpha_{g_i}(x_s)\,\varepsilon(g_i,s)\bigr)\,
  \varepsilon(k,g_j)
  =\varepsilon(k,g_i)^{-1}\,\alpha_k\bigl(\sigma_\varepsilon(x)_{ij}\bigr)\,\varepsilon(k,g_j).
$$
In matrix form this reads
$$
  P\,\sigma_\varepsilon(x)\,P^{-1}=D^{-1}\,\alpha_k\bigl(\sigma_\varepsilon(x)\bigr)\,D .
$$
Taking determinants we obtain
$\Delta_\varepsilon(x)=\det\alpha_k(\sigma_\varepsilon(x))=\alpha_k(\Delta_\varepsilon(x))$. As
$k\in G$ is arbitrary, $\Delta_\varepsilon(x)\in K^G=F$. Multiplicativity follows from
Theorem~\ref{matrix}(ii). If we change the enumeration of $G$, the rows and
the columns of $\sigma_\varepsilon(x)$ are permuted by the same permutation, so
$\sigma_\varepsilon(x)$ is replaced by $Q\sigma_\varepsilon(x)Q^{-1}$ for a permutation
matrix $Q$, and the determinant does not change. Finally, if $x$ is a unit, then
$\Delta_\varepsilon(x)\Delta_\varepsilon(x^{-1})=\Delta_\varepsilon(1)=1$, so
$\Delta_\varepsilon(x)\in\Ftimes$.
\item By Theorem~\ref{matrix}(ii),
$\Delta_\varepsilon(c)=\det D(c)=\prod_{k\in G}\alpha_k(c)$ for $c\in K$. The map
$k\mapsto\alpha_k$ is a homomorphism from $G$ onto $\Gal(K/F)$ with kernel $N$,
so every element of $\Gal(K/F)$ is equal to $\alpha_k$ for exactly $|N|$
elements $k\in G$. Hence
$$
  \prod_{k\in G}\alpha_k(c)=\Bigl(\prod_{\tau\in\Gal(K/F)}\tau(c)\Bigr)^{|N|}
  =\Nm_{K/F}(c)^{|N|}.
$$
Next let $g\in G$. By \eqref{mult}, $u_{g_i}u_g=\varepsilon(g_i,g)u_{g_ig}$. So the
$i$-th row of $\sigma_\varepsilon(u_g)$ has exactly one nonzero entry, equal to
$\varepsilon(g_i,g)$, in the column $\rho(i)$ defined by $g_{\rho(i)}=g_ig$. Hence
$\sigma_\varepsilon(u_g)=\sum_i\varepsilon(g_i,g)E_{i,\rho(i)}$, and its determinant is
$\sgn(\rho)\prod_{i}\varepsilon(g_i,g)$. Under the enumeration of $G$, the
permutation $\rho$ of $\{1,\dots,n\}$ correspond to the permutation $\rho_g$ of
$G$, so $\sgn(\rho)=\sgn(\rho_g)$.
\item By Theorem~\ref{matrix}(iv),
$\sigma_{\varepsilon'}(\varphi(x))=D_\delta^{-1}\sigma_\varepsilon(x)D_\delta$ when $H$ is
enumerated as $\psi(g_1),\dots,\psi(g_n)$. So
$\Delta_{\varepsilon'}(\varphi(x))=\Delta_\varepsilon(x)$ for this enumeration, and by (i)
$\Delta_{\varepsilon'}$ does not depend on the enumeration.
\item If $\alpha$ is faithful, then $N=1$, $[K:F]=n$, and
$R=(K/F,G,\varepsilon)$ is a central simple $F$-algebra of degree $n$ with maximal
subfield $K$ \cite[Theorem~29.6]{Rei}. As $\sigma_\varepsilon$ is $F$-linear, the map
$$
  \sigma_K\colon R\otimes_FK\longrightarrow M_n(K),\qquad
  x\otimes c\longmapsto c\,\sigma_\varepsilon(x),
$$
is well defined and $K$-linear. It is multiplicative, because scalar matrices
commute with all matrices, so
$\sigma_K\bigl((x\otimes c)(y\otimes c')\bigr)=cc'\sigma_\varepsilon(x)\sigma_\varepsilon(y)
=\bigl(c\sigma_\varepsilon(x)\bigr)\bigl(c'\sigma_\varepsilon(y)\bigr)$. So $\sigma_K$ is a
homomorphism of $K$-algebras with $\sigma_K(1\otimes1)=I_n$. Its domain is a
central simple $K$-algebra, so its kernel, which is a proper two-sided ideal, is
zero. Both sides have $K$-dimension $n^2$, so $\sigma_K$ is an isomorphism, that
is a splitting of $R$ over $K$. Taking $A=R$, $L=K$ and $\iota=\sigma_K$
in the definition above gives
$$
  \Nrd_{R/F}(x)=\det\bigl(\sigma_K(x\otimes1)\bigr)
  =\det\sigma_\varepsilon(x)=\Delta_\varepsilon(x).
$$
\item Let $\rho_x(z)=zx$ and $\ell_x(z)=xz$ for $z\in R$. Since
$(cz)x=c(zx)$ for $c\in K$, the map $\rho_x$ is $K$-linear, and by
\eqref{rightmult} its matrix in the basis $(u_g)_{g\in G}$, acting on row
vectors, is $\sigma_\varepsilon(x)$. Let $T$ be a $K$-linear endomorphism of a
finite-dimensional $K$-vector space. Comparing the constant terms in
\cite[Theorem~9.10(ii)--(iii)]{Rei}, we get
$$
  \det_F T=\Nm_{K/F}(\det_K T).
$$
As $\Delta_\varepsilon(x)\in F$ by (i), we get
$\det_F\rho_x=\Nm_{K/F}(\Delta_\varepsilon(x))=\Delta_\varepsilon(x)^{[K:F]}$.

It remains to show that $\det_F\ell_x=\det_F\rho_x$. Let $f\colon R\to F$,
$f(z)=\Tr_{K/F}(z_1)$, and let $B(a,b)=f(ab)$ for $a,b\in R$. Then $B$ is an
$F$-bilinear form on $R$. Since $\dim_F R<\infty$, the form $B$ is
nondegenerate if and only if for every $a\ne0$ there exists
$b\in R$ with $B(a,b)\ne0$. Let $a\neq 0$ and choose $g$ with $a_g\neq 0$. For $c\in K$, the coefficient of $a\,cu_{g^{-1}}$ at
$1$ comes only from the term $a_gu_g\cdot cu_{g^{-1}}$, so it is
$a_g\alpha_g(c)\varepsilon(g,g^{-1})$. Hence
$$
  B(a,cu_{g^{-1}})=\Tr_{K/F}\bigl(a_g\,\varepsilon(g,g^{-1})\,\alpha_g(c)\bigr).
$$
As $c$ runs over $K$, so does $a_g\varepsilon(g,g^{-1})\alpha_g(c)$, and the trace
$\Tr_{K/F}$ of the separable extension $K/F$ is not identically zero. Thus
$B(a,b)\neq0$ for some $b=cu_{g^{-1}}$, so $B$ is nondegenerate.
For finite fields, see \cite[Proposition~5, equation~(4)]{DPM}. Since
$B(\rho_x(a),b)=f(axb)=B(a,\ell_x(b))$ for all $a,b\in R$, the map $\rho_x$ is
the adjoint of $\ell_x$ with respect to $B$. In matrix terms, if $Z$ is the
invertible Gram matrix of $B$ in an $F$-basis of $R$, and $A_\rho$ and $A_\ell$
are the matrices of $\rho_x$ and $\ell_x$ acting on column vectors, then
$A_\rho^{\mathsf T}Z=ZA_\ell$. So $A_\ell=Z^{-1}A_\rho^{\mathsf T}Z$ and
$\det_F\ell_x=\det_F\rho_x$.\qedhere
\end{enumerate}
\end{proof}

Parts (i)--(iii) and (v) hold for every action. When $\alpha$ is faithful,
the map $\sigma_K$ in the proof of (iv) splits $R$ over $K$, and (v)
gives the usual relation between the norm and the reduced norm
\cite[equation~(9.7)]{Rei}.

Here we use right multiplication on a left $K$-space. Shashidhar et al. use left multiplication on a right $K$-space to construct space--time
block codes \cite[Section~III]{SRS}. In such a code, a matrix specifies
the symbols sent by several antennas over successive time slots.

El Badry et al. characterize
linear complementary dual (LCD) skew group codes by self-adjoint
idempotent generators \cite[Proposition~13]{EHM}. For any $\varepsilon$ and faithful $\alpha$, the ring $K^\varepsilon_\alpha G$ is the crossed-product algebra
$(K/F,G,\varepsilon)$, where $F$ is the fixed field, and it is isomorphic to a full
matrix algebra over $F$ if and only if $[\varepsilon]=1$ \cite[Corollary~29.8]{Rei}.

\begin{example}\label{cyclic}
Let $G=C_n=\langle g\rangle$, enumerated as $1,g,\dots,g^{n-1}$, and let
$\sigma=\alpha_g$. For $n=1$ take $\lambda=1$. By \cite[equations~(39)--(41)]{GR}, every cocycle is
cohomologous to a cocycle $\varepsilon_\lambda$ for
which $u_{g^i}=u_g^i$ for $0\le i<n$ and $u_g^n=\lambda\in(K^\sigma)^\times$, and
$R\cong K[X,\sigma]/(X^n-\lambda)$, where $K[X,\sigma]$ is the skew polynomial
ring with $Xa=\sigma(a)X$. Take $\varepsilon=\varepsilon_\lambda$. For
$x=\sum_jx_ju_g^j$, the entry of $\sigma_\varepsilon(x)$ in row $i$ and column $k$,
with $0\le i,k<n$, is
$$
  \sigma^i\bigl(x_{k-i}\bigr)\ \text{ if } k\ge i,\qquad
  \lambda\,\sigma^i\bigl(x_{n+k-i}\bigr)\ \text{ if } k<i .
$$
The rows of $\sigma_\varepsilon(x)$ are the successive skew
$\lambda$-constacyclic shifts of $x$. By Theorem~\ref{matrix}(i), they span
the code $Rx$. For finite $K$, this matrix is the $(\sigma,\lambda)$-circulant
of \cite[Definition~3.1]{FGL}, and the description of its row space agrees
with \cite[Proposition~3.3]{FGL}. Here $X^n-\lambda$ is central since
$\sigma^n=\Id_K$ and $\sigma(\lambda)=\lambda$ \cite[Remark~2.2]{FGL}.
\end{example}

In the following example, we show that for a fixed action, the existence
of a proper nonzero code can depend on the cohomology class $[\varepsilon]$.

\begin{example}\label{quaternion}
Let $G=C_2=\langle g\rangle$ act on $K=\CC$ by complex conjugation,
$\alpha_g(z)=\overline z$. This action is faithful and $F=\RRR$.
By \cite[equation~(44)]{GR},
$H^2_\alpha(C_2,\CC^\times)\cong\RRR^\times/\Nm_{\CC/\RRR}(\CC^\times)
=\RRR^\times/\RRR_{>0}$, which has order $2$. Since $u_g^2=\varepsilon(g,g)$, we may choose representatives with
$u_g^2=1$ and $u_g^2=-1$. The first gives $\CC_\alpha C_2\cong M_2(\RRR)$
and the second gives the real quaternion algebra $\mathbb{H}$. For $x=z+wu_g$ in the second ring,
\eqref{sigma} gives
$$
  \sigma_\varepsilon(x)=\begin{pmatrix} z & w\\ -\overline w & \overline z\end{pmatrix},
  \qquad \Delta_\varepsilon(x)=|z|^2+|w|^2,
$$
so $\Nrd_{\mathbb H/\RRR}(z+wu_g)=|z|^2+|w|^2$.
The algebra $\mathbb H$ is a division ring, so its only codes are
$0$ and $\mathbb H$. In $M_2(\RRR)$, the matrices with zero second
column form a proper nonzero left ideal.
\end{example}

\begin{remark}\label{rings}
Let $S$ be
a commutative ring, let $\alpha\colon G\to\Aut(S)$ be a group homomorphism, and
let $\varepsilon$ be a normalized cocycle with values in the unit group $S^\times$.
The crossed product $S^\varepsilon_\alpha G$ and the matrix $\sigma_\varepsilon(x)$ are
defined by \eqref{mult} and \eqref{sigma}. The proofs of
Theorem~\ref{matrix}(ii) and (iv) and of Theorem~\ref{det}(i) and (iii) use
only the cocycle identity, the fact that the maps $\alpha_k$ are ring
automorphisms, and \cite[Lemma~3.2]{GR}, which is stated for commutative rings.
So these statement hold for $S^\varepsilon_\alpha G$, with $F$ replaced by the fixed
ring $S^G$. The proof of Theorem~\ref{matrix}(iii) shows that $x$ is a unit of
$S^\varepsilon_\alpha G$ if and only if $\det\sigma_\varepsilon(x)\in S^\times$, since a
square matrix over $S$ is invertible if and only if its determinant is a unit.
Also $\Delta_\varepsilon(c)=\prod_{k\in G}\alpha_k(c)$ for $c\in S$. Let now
$\alpha=1$ and $G=\langle g\rangle$ be cyclic of order $n$. Put
$\lambda=u_g^n\in S^\times$. The change of basis in the proof of
\cite[Theorem~2.3]{DFPM} sends the basis element of degree $g^i$ in
$S^{\varepsilon_\lambda}G$ to $u_g^i\in S^\times u_{g^i}$ in $S^\varepsilon G$. So, by the last paragraph of the proof of
Theorem~\ref{matrix}(iv), every cocycle over $S$ is cohomologous to one of the
cocycles $\varepsilon_\lambda$ of \cite[equation~(40)]{GR}. The twisted group rings
for $\varepsilon_\lambda$ and $\varepsilon_\mu$ admit an $S$-algebra isomorphism
$u_t\mapsto\delta(t)\widetilde u_t$ with $\delta(t)\in S^\times$ for all $t\in G$
if and only if $\lambda\mu^{-1}$ is an $n$-th power in
$S^\times$ \cite[Proposition~2.5]{As}.
\end{remark}

\section{Two cyclic factors}\label{twofactors}

Let $A=\langle g\rangle\times\langle h\rangle\cong C_n\times C_m$ with $n,m\ge1$.
Suppose that $\alpha_g$ has order $n$ and $\alpha_h=\Id_K$.
Then $F=K^{\alpha_g}$, $[K:F]=n$ and $N=\langle h\rangle$.
For $\lambda,\mu\in\Ftimes$, let $R_A(\lambda,\mu)=K^{\varepsilon_{\lambda,\mu}}_\alpha A$ with
$$
 \varepsilon_{\lambda,\mu}(g^ih^k,g^jh^l)=\lambda^{\lfloor(i+j)/n\rfloor}
 \mu^{\lfloor(k+l)/m\rfloor}\qquad(0\le i,j<n,\ 0\le k,l<m).
$$
The commuting lifts satisfy $u_g^n=\lambda$, $u_h^m=\mu$ (take $\lambda=1$
if $n=1$, $\mu=1$ if $m=1$). By \cite[Theorem~4.2]{SN26}, every crossed product
$K^\varepsilon_\alpha A$ is Hamming isometric to some $R_A(\lambda,\mu)$, and the
isometry classes of these rings are determined there.

\begin{theorem}\label{abelian}
There is an isomorphism of $F$-algebras
$$
  R_A(\lambda,\mu)\ \cong\ (K/F,\alpha_g,\lambda)\otimes_F F[Y]/(Y^m-\mu),
$$
where $(K/F,\alpha_g,\lambda)=\bigoplus_{i<n}Ku_g^i$ is a cyclic algebra. If $K$
is finite, then $R_A(\lambda,\mu)\cong M_n(S)$ with $S=F[Y]/(Y^m-\mu)$, the twisted
skew group codes of $R_A(\lambda,\mu)$ correspond bijectively to the
$S$-submodules $W$ of $S^n$, and the code corresponding to $W$ has $K$-dimension
$\dim_FW$.
\end{theorem}

\begin{proof}
Write $[t]_s$ for the least nonnegative residue modulo $s$. Let $B=\bigoplus_{i<n}Ku_g^i$ and $T=\bigoplus_{k<m}Fu_h^k$. Since
$u_g^iu_g^j=\lambda^{\lfloor(i+j)/n\rfloor}u_g^{[i+j]_n}$ and $u_g^i a=\alpha_g^i(a)u_g^i$,
the subring $B$ is the cyclic algebra $(K/F,\alpha_g,\lambda)$. The elements
$u_h^k$, $0\le k<m$, are linearly independent over $K$, hence over $F$, and
$u_h^m=\mu\in F$, so $T\cong F[Y]/(Y^m-\mu)$. The element $u_h$ commutes with $K$
and with $u_g$, so $T$ commutes with $B$, and the map
$B\otimes_FT\to R_A(\lambda,\mu)$, $b\otimes t\mapsto bt$, is a homomorphism of
$F$-algebras. It is onto, because its image contains $K$ and the elements
$u_g^iu_h^k$. Both sides have $F$-dimension $n^2m$, so it is an isomorphism.

Let $K$ be finite. As the norm is onto, there is $a\in\Kx$ with
$\Nm_{K/F}(a)=\lambda^{-1}$. Then $X=au_g$ satisfies $X^n=1$ and
$Xc=\alpha_g(c)X$ for $c\in K$, and the elements $X^i$, $0\le i<n$, form a
$K$-basis of $B$. So $B$ is isomorphic to the skew group ring of the cyclic group
$\langle g\rangle$, which acts faithfully on $K$, and $B\cong M_n(F)$ by
\cite[Theorem~2.7(3)]{Mont}. As $T\cong S$, we get
$R_A(\lambda,\mu)\cong B\otimes_FT\cong M_n(F)\otimes_FS\cong M_n(S)$. Let $L$ be a
left ideal of
$M_n(S)$, and let $W\subseteq S^n$ be the set of rows of the elements of $L$. For
$Z\in M_n(S)$ the matrix $E_{1i}Z$ has first row equals to the $i$-th row of $Z$,
and $E_{j1}Z$ has $j$-th row equal to the first row of $Z$ and all other rows
zero. Using these matrices one sees that $W$ is the set of first rows of the
elements of $L$, that $W$ is an $S$-submodule of $S^n$, and that $L$ is the set
of matrices whose rows lie in $W$. Conversely, for every $S$-submodule $W$ of
$S^n$, the matrices with rows in $W$ form a left ideal. Thus $L\leftrightarrow W$
is a bijection and $\dim_F L=n\dim_F W$. Let $C$ be the left ideal of
$R_A(\lambda,\mu)$ corresponding to $L$. Since the isomorphism is
$F$-linear and $[K:F]=n$, we get
\begin{equation*}
  \dim_K C=\frac{\dim_F L}{[K:F]}=\frac{n\dim_F W}{n}=\dim_F W.
  \qedhere
\end{equation*}
\end{proof}

The isomorphism $R_A(\lambda,\mu)\cong M_n(S)$ need not preserve the
homogeneous basis. The submodule $W$ determines the dimension of the
code. To compute Hamming weights, we use the original basis.

Let $r$ be a prime power. For $0\le j\le n$, denote by
$\binom{n}{j}_{r}$ the number of $j$-dimensional
subspaces of $\FF_{r}^n$.
\begin{corollary}\label{count}
Let $K$ be finite, let $q=|F|$, and let $\mu\in\Ftimes$.
\begin{enumerate}[(i)]
\item $R_A(\lambda,\mu)$ is simple if and only if $Y^m-\mu$ is irreducible
over $F$.
\item Assume that $\charac F\nmid m$, and let $Y^m-\mu=f_1\cdots f_s$ with
pairwise distinct monic irreducible $f_i\in F[Y]$ of degrees $d_i$. Then the
number of twisted skew group codes of $K$-dimension $k$ in $R_A(\lambda,\mu)$ is
$$
  \sum_{(k_1,\dots,k_s)}\ \prod_{i=1}^{s}\binom{n}{k_i}_{q^{d_i}},
$$
where the sum runs over the tuples with $0\le k_i\le n$ and
$\sum_id_ik_i=k$.
\end{enumerate}
\end{corollary}

\begin{proof}
\begin{enumerate}[(i)]
\item By Theorem~\ref{abelian}, $R_A(\lambda,\mu)\cong M_n(S)$, which is
simple if and only if the commutative ring $S$ is a field, that is $Y^m-\mu$ is
irreducible.
\item As $\charac F\nmid m$, the polynomial $Y^m-\mu$ is separable, and
$S\cong\prod_iF[Y]/(f_i)$ with $F[Y]/(f_i)\cong\FF_{q^{d_i}}$. An $S$-submodule $W$
of $S^n$ is a tuple of subspaces $W_i\le\FF_{q^{d_i}}^n$, and
$\dim_FW=\sum_i d_i\dim_{\FF_{q^{d_i}}}W_i$. Theorem~\ref{abelian} gives the count.\qedhere
\end{enumerate}
\end{proof}

\begin{example}\label{f9count}
Take $K=\FF_9$, $n=m=2$, $q=3$ and $\lambda=1$. For $\mu=1$ we have
$Y^2-1=(Y-1)(Y+1)$, and Corollary~\ref{count} gives $8$, $18$, $8$ and $1$
codes of $K$-dimension $1$, $2$, $3$ and $4$. For $\mu=-1$ the polynomial
$Y^2+1$ is irreducible over $\FF_3$, so $R_A(1,-1)\cong M_2(\FF_9)$ is simple
although $\alpha$ is not faithful, and it has $10$ codes of $K$-dimension $2$ and
none of $K$-dimension $1$ or $3$. The enumeration in \ref{gap} confirms these counts.
All $10$ codes of dimension $2$ in $R_A(1,-1)$ have minimum distance $2$.
In $R_A(1,1)$, exactly $8$ of the $18$ codes of dimension $2$ are
maximum distance separable (MDS) with parameters $[4,2,3]$.
\end{example}

\section{Split metacyclic groups over arbitrary fields}\label{metageneral}

Let $n,m,k$ be positive integers with $k^n\equiv1\pmod m$. Put
$$
  G=G_{n,m,k}=\langle x,y\mid x^n=y^m=1,\ xyx^{-1}=y^k\rangle.
$$
Thus $k$ specifies the action of $x$ on $\langle y\rangle$.
Every element of $G$ can be written uniquely as $x^iy^j$ with $0\le i<n$ and
$0\le j<m$. The symbols $[t]_n$ and $[t]_m$ denote the
residues of an integer $t$ in $\{0,\dots,n-1\}$ and $\{0,\dots,m-1\}$. Since
$xyx^{-1}=y^k$ and $k^n\equiv1\pmod m$, we have $x^{-1}yx=y^{k^{n-1}}$, and hence
$x^{-r}y^jx^r=y^{jk^{n-r}}$ for $0\le r\le n$. So
$$
  x^iy^j\cdot x^ry^s=x^{[i+r]_n}\,y^{[jk^{n-r}+s]_m}
  \qquad (0\le i,r<n,\ 0\le j,s<m).
$$
We first let $K$ be an arbitrary field, with $\alpha_y=\Id_K$ and $\alpha_x$ of
order $e$ dividing $n$, so that $F=K^{\alpha_x}$ and $[K:F]=e$. For
$\lambda\in\Ftimes$, we obtain $\varepsilon_\lambda$ from the cyclic
quotient $Q=G/\langle y\rangle\cong C_n$. Let $\pi\colon G\to Q$ be the
quotient map and put $\overline x=\pi(x)$. Since $\alpha_y=\Id_K$,
the action of $G$ on $K$ factors through $Q$. On $Q$ take the cocycle
of \cite[equation~(40)]{GR},
$$
  \overline\varepsilon_\lambda(\overline x^i,\overline x^{i'})
  =\lambda^{\lfloor(i+i')/n\rfloor}\qquad (0\le i,i'<n).
$$
For $t,t'\in G$ put
$$
  \varepsilon_\lambda(t,t')
  =\overline\varepsilon_\lambda\bigl(\pi(t),\pi(t')\bigr).
$$
Thus for $t\in x^i\langle y\rangle$ and $t'\in x^{i'}\langle y\rangle$
with $0\le i,i'<n$, the value is $1$ if $i+i'<n$ and $\lambda$ otherwise.
For $\alpha=1$ and finite $K$, this is the cocycle of
\cite[Proposition~4.2]{MKON}.

\begin{proposition}\label{metamatrix}
For $\lambda\in\Ftimes$ put $B_\lambda=K^{\varepsilon_\lambda}_\alpha G_{n,m,k}$.
\begin{enumerate}[(i)]
\item In $B_\lambda$ we have $u_{x^iy^j}=u_x^iu_y^j$, and for $a,b\in K$
$$
  \bigl(au_x^iu_y^j\bigr)\bigl(bu_x^ru_y^s\bigr)
  =a\,\alpha_x^i(b)\,\lambda^{\lfloor(i+r)/n\rfloor}\,
  u_x^{[i+r]_n}u_y^{[jk^{n-r}+s]_m}.
$$
\item Order the basis lexicographically in $(i,j)$, and let
$v=\sum_{r,s}a_{r,s}u_x^ru_y^s$. Then the row of $\sigma_{\varepsilon_\lambda}(v)$
indexed by $(i,j)$ has the entry
$\alpha_x^i(a_{r,s})\lambda^{\lfloor(i+r)/n\rfloor}$ in the column indexed by
$\bigl([i+r]_n,[jk^{n-r}+s]_m\bigr)$ for all $0\le r<n$ and $0\le s<m$.
\item For $\lambda,\mu\in\Ftimes$ we have $[\varepsilon_\lambda]=[\varepsilon_\mu]$
if and only if $\mu/\lambda=\Nm_{K/F}(a)^{n/e}$ for some $a\in\Kx$. In
particular, if $K$ is finite, then $[\varepsilon_\lambda]=[\varepsilon_\mu]$ if and only if
$\mu/\lambda\in(\Ftimes)^{n/e}$.
\item Put $S_1=\bigoplus_{j<m}Ku_y^j$, a subring isomorphic to
$K[Y]/(Y^m-1)$, and let $\tau(c)=u_xcu_x^{-1}$ for $c\in S_1$, so that $\tau$
is the automorphism of $S_1$ with $\tau(a)=\alpha_x(a)$ for $a\in K$ and
$\tau(u_y)=u_y^k$. Then $B_\lambda=\bigoplus_{i<n}S_1u_x^i$, and
$\wt\bigl(\sum_ic_iu_x^i\bigr)=\sum_i\wt(c_i)$ for $c_i\in S_1$, where $\wt(c_i)$
is taken in the basis $(u_y^j)_{j<m}$. A $K$-subspace $C\subseteq B_\lambda$ is a
left ideal if and only if the set $\Phi(C)$ of tuples $(c_0,\dots,c_{n-1})$ with
$\sum_ic_iu_x^i\in C$ is an $S_1$-submodule of $S_1^n$ which contains
$(\lambda\tau(c_{n-1}),\tau(c_0),\dots,\tau(c_{n-2}))$ whenever it contains
$(c_0,\dots,c_{n-1})$.
\end{enumerate}
\end{proposition}

\begin{proof}
If $n=1$, then $x=1$, $\varepsilon_\lambda=1$ and $B_\lambda=K[C_m]$.
The products and rows in (i) and (ii) are those of this group ring.
In (iii) $e=1$ and the norm is the identity. In (iv) $\tau$ is the
identity and every $S_1$-submodule is stable under the unit scalar
$\lambda$. This proves all four assertions in this case. Suppose $n\ge2$.
\begin{enumerate}[(i)]
\item By definition, $\varepsilon_\lambda(t,t')=1$ when
$t\in x^i\langle y\rangle$ and $t'\in x^{i'}\langle y\rangle$ with $i+i'<n$. Hence
$u_yu_{y^j}=u_{y^{j+1}}$ for all $j$, so $u_{y^j}=u_y^j$ for $0\le j\le m$ and
$u_y^m=u_1=1$. Next $u_xu_{x^i}=u_{x^{i+1}}$ for $0\le i<n-1$, so
$u_{x^i}=u_x^i$ for $0\le i<n$, and $u_x^n=u_xu_{x^{n-1}}=\varepsilon_\lambda(x,x^{n-1})=\lambda$.
Also $u_{x^i}u_{y^j}=u_{x^iy^j}$, so $u_{x^iy^j}=u_x^iu_y^j$. As $xy=y^kx$, we get
$$
  u_xu_y=\varepsilon_\lambda(x,y)\,u_{xy}=u_{xy}=u_{y^kx}=\varepsilon_\lambda(y^k,x)^{-1}u_{y^k}u_x
  =u_y^ku_x ,
$$
that is $u_xu_yu_x^{-1}=u_y^k$. Conjugation by $u_x$ is a ring automorphism, so
it maps $u_y^{k^{n-1}}$ to $u_y^{k^n}=u_y$, because $u_y^m=1$ and
$k^n\equiv1\pmod m$. So $u_x^{-1}u_yu_x=u_y^{k^{n-1}}$, and by induction on $r$
we get $u_y^ju_x^r=u_x^ru_y^{jk^{(n-1)r}}=u_x^ru_y^{[jk^{n-r}]_m}$ for $0\le r<n$.
Since $\alpha_y=\Id_K$, the element $u_y$ commutes with $K$. The element
$\lambda\in F$ commutes with $K$, with $u_x$ and with $u_y$, so
$u_x^iu_x^r=\lambda^{\lfloor(i+r)/n\rfloor}u_x^{[i+r]_n}$. Therefore
$$
  \bigl(au_x^iu_y^j\bigr)\bigl(bu_x^ru_y^s\bigr)
  =a\,\alpha_x^i(b)\,u_x^iu_x^r\,u_y^{[jk^{n-r}]_m}u_y^s
  =a\,\alpha_x^i(b)\,\lambda^{\lfloor(i+r)/n\rfloor}\,
  u_x^{[i+r]_n}u_y^{[jk^{n-r}+s]_m}.
$$
\item By Theorem~\ref{matrix}(i), the row indexed by $(i,j)$ is the
coordinate vector of $u_x^iu_y^jv$, and (i) with $a=1$ computes this product
term by term.
\item For $a\in\Kx$ we have
$(au_x)^n=a\,\alpha_x(a)\cdots\alpha_x^{n-1}(a)\,u_x^n$. As $\alpha_x$ has order $e$
and generates $\Gal(K/F)$, we get
$\prod_{t=0}^{n-1}\alpha_x^t(a)=\Nm_{K/F}(a)^{n/e}$.

$(\Leftarrow)$ Let $\mu=\Nm_{K/F}(a)^{n/e}\lambda$. In $B_\lambda$ put $X=au_x$
and $Y=u_y$. Then $X^n=\mu$, $Y^m=1$, $Xc=\alpha_x(c)X$ and $Yc=cY$ for $c\in K$,
and $XYX^{-1}=au_y^ka^{-1}=Y^k$ because $u_y$ commutes with $K$. The proof of (i)
used only these relations. So the elements $X^iY^j\in\Kx u_{x^iy^j}$ multiply by
the formula of (i) with $\mu$ in place of $\lambda$. Write
$(\widetilde u_t)_{t\in G}$ for the basis of $B_\mu$. The $K$-linear map
$B_\mu\to B_\lambda$ which sends $\widetilde u_x^i\widetilde u_y^j$ to $X^iY^j$ is a ring isomorphism.
It fixes $K$ pointwise and maps each basis element of $B_\mu$ of degree $t$ into
$\Kx u_t$. By the last paragraph of the proof of Theorem~\ref{matrix}(iv), we
get $[\varepsilon_\mu]=[\varepsilon_\lambda]$.

$(\Rightarrow)$ If $\varepsilon_\mu=\varepsilon_\lambda\cdot\cb\delta$, then
Theorem~\ref{matrix}(iv) gives an isomorphism $\varphi\colon B_\mu\to B_\lambda$
fixing $K$ pointwise with $\varphi(\widetilde u_x)=au_x$, where $a=\delta(x)$ and
$\widetilde u_x$ is the basis element of $B_\mu$ of degree $x$. Since $\mu\in K$,
we get $\mu=\varphi(\widetilde u_x^n)=(au_x)^n=\Nm_{K/F}(a)^{n/e}\lambda$.

If $K$ is finite, then $\Nm_{K/F}$ is onto $\Ftimes$, and the second claim
folows.
\item As $u_y$ commutes with $K$ and $u_y^m=1$, the subring $S_1$ is
isomorphic to $K[Y]/(Y^m-1)$, and $\tau$ is as stated by (i). By (i),
$u_y^ju_x^i=u_x^iu_y^{[jk^{n-i}]_m}=u_{x^iy^{[jk^{n-i}]_m}}$, and
$j\mapsto[jk^{n-i}]_m$ is a bijection of $\{0,\dots,m-1\}$, because $k$ is a
unit modulo $m$. So the elements $u_y^ju_x^i$, $0\le j<m$, are the basis
elements $u_{x^iy^{j'}}$, $0\le j'<m$, in another order. This gives the
decomposition $B_\lambda=\bigoplus_iS_1u_x^i$, and the weight formula, because
the coordinates of $\sum_ic_iu_x^i$ are the coefficients of the $c_i$. The ring
$B_\lambda$ is generated by $S_1$ and $u_x$. So a $K$-subspace $C$ is a left
ideal if and only if $S_1C\subseteq C$ and $u_xC\subseteq C$. As
$c\sum_ic_iu_x^i=\sum_i(cc_i)u_x^i$ for $c\in S_1$, the first condition says that
$\Phi(C)$ is an $S_1$-submodule. As $u_xc_i=\tau(c_i)u_x$ and $u_x^n=\lambda$ is
central in $B_\lambda$,
$$
  u_x\sum_{i<n}c_iu_x^i=\sum_{i<n}\tau(c_i)u_x^{i+1}
  =\lambda\tau(c_{n-1})+\sum_{1\le i<n}\tau(c_{i-1})u_x^i ,
$$
which gives the second condition.\qedhere
\end{enumerate}
\end{proof}

For $\alpha=1$ we have $e=1$ and $F=K$, and (iii) reduces to an $n$-th-power
criterion. Over finite fields this is \cite[Proposition~4.10]{MKON},
and (iv) recovers the metacyclic shift in \cite[Theorem~4.8]{MKON}. In (i) the exponent of $u_y$ involves
$k^{n-r}\equiv k^{-r}\pmod m$, because $u_y^j$ is moved across $u_x^r$ from left
to right.

Part (iii) also follows from the quotient map $\pi\colon G\to Q$.
The map on cohomology induced by $\pi$, called the inflation map, is
$$
  H^2(Q,\Kx)\longrightarrow H^2_\alpha(G,\Kx),\qquad
  [b]\longmapsto [b\circ(\pi\times\pi)].
$$
Its composite with restriction to $\langle x\rangle$ is an isomorphism
because $\pi|_{\langle x\rangle}\colon\langle x\rangle\to Q$ is an
isomorphism compatible with the actions on $\Kx$. Hence the inflation
map is injective, and $[\varepsilon_\lambda]=[\varepsilon_\mu]$ if and
only if $[\overline\varepsilon_\lambda]=[\overline\varepsilon_\mu]$. By
\cite[equations~(42)--(44)]{GR}, this holds if and only if $\mu/\lambda$ is a
value of the norm map $a\mapsto\prod_{t=0}^{n-1}\alpha_x^t(a)=\Nm_{K/F}(a)^{n/e}$
of this cyclic group.

\begin{remark}
If $K$ is finite and $\gcd(n/e,|F|-1)=1$, then $(\Ftimes)^{n/e}=\Ftimes$, so all
the rings $B_\lambda$ are isometric to $B_1=K_\alpha G_{n,m,k}$. For $\alpha=1$
this happens when $\gcd(n,|K|-1)=1$, for instance for $n=3$ over $\FF_3$ or
$\FF_5$. In that case the twisted metacyclic codes obtained from the cocycles
$\varepsilon_\lambda$ are monomially equivalent to ordinary metacyclic group codes, by
Theorem~\ref{matrix}(iv).
\end{remark}

%=====================================================================
\section{Split metacyclic groups over finite fields}\label{metafinite}

In this section $q$ is a prime power, $K=\FF_{q^n}$, and the group
$G=G_{n,m,k}$ of Section~\ref{metageneral} acts on $K$ by $\alpha_y=\Id_K$ and
$\alpha_x(a)=a^q$. Then $N=\langle y\rangle$ and $F=\FF_q$. Put
$$
  E=\sum_{j=0}^{n-1}q^{n-1-j}k^j,\qquad w=\frac{k^n-1}{m},
$$
so that $(q-k)E+mw=q^n-1$, and let $g=\gcd(m,q-k)\ge1$ be the positive greatest
common divisor of $m$ and $q-k$. For $\mu,\kappa\in\Kx$ with
\begin{equation}\label{P}
  \kappa^m=\mu^{q-k},\qquad \kappa^E\mu^w=1,
\end{equation}
let $S_\mu=K[Y]/(Y^m-\mu)$, and put
$$
  R_G(\mu,\kappa)=S_\mu[X,\tau]/(X^n-1),
$$
where $\tau$ is the ring automorphism of $S_\mu$ described below, and
$S_\mu[X,\tau]$ is the skew polynomial ring with $Xs=\tau(s)X$ for $s\in S_\mu$.

The ring endomorphism of $K[Y]$ with
$a\mapsto a^q$ for $a\in K$ and $Y\mapsto\kappa Y^k$ induces a ring
automorphism $\tau$ of $S_\mu$ with $\tau^n=\Id_{S_\mu}$. Hence $X^n-1$ is central
in $S_\mu[X,\tau]$, and $R_G(\mu,\kappa)=\bigoplus_{i<n}S_\mu X^i$ with
$S_\mu=\bigoplus_{j<m}KY^j$. As in \cite[Theorem~5.1(i)]{SN26}, the elements
$w_{x^iy^j}=X^iY^j$, $0\le i<n$, $0\le j<m$, form the homogeneous
basis of $R_G(\mu,\kappa)=K^{\varepsilon'}_\alpha G$. Every crossed
product $K^\varepsilon_\alpha G$ is Hamming isometric to some
$R_G(\mu,\kappa)$. The isometry classes correspond to the positive
divisors of $g$. The divisor attached to $R_G(\mu,\kappa)$ is the
multiplicative order of
$\eta(\mu,\kappa)=\mu^{(q-k)/g}\kappa^{-m/g}$
\cite[Theorem~5.1(ii)--(iii)]{SN26}.

\begin{theorem}\label{meta}
Let $(\mu,\kappa)$ satisfy \eqref{P}, and let
$T=\{s\in S_\mu\mid\tau(s)=s\}$.
\begin{enumerate}[(i)]
\item $T$ is an $F$-subalgebra of $S_\mu$ of dimension $m$, and the
multiplication map $K\otimes_FT\to S_\mu$ is an isomorphism of $K$-algebras.
There is an isomorphism of $F$-algebras $R_G(\mu,\kappa)\cong M_n(T)$, and $T$ is
the centre of $R_G(\mu,\kappa)$. The twisted skew group codes of $R_G(\mu,\kappa)$
correspond bijectively to the $T$-submodules $W$ of $T^n$, and the code
corresponding to $W$ has $K$-dimension $\dim_FW$.
\item Suppose that $\charac K\nmid m$, and let $\Omega$ be the set of
roots of $Y^m-\mu$ in an algebraic closure $\overline K$ of $K$. For every
$\rho\in\Omega$ there is a unique $\pi(\rho)\in\Omega$ with
$\pi(\rho)^k=\kappa^{-1}\rho^q$, and $\pi$ is a permutation of $\Omega$. If
$\ell_1,\dots,\ell_s$ are the lengths of the cycles of $\pi$, then
$$
  T\cong\prod_{i=1}^s\FF_{q^{\ell_i}},\qquad
  R_G(\mu,\kappa)\cong\prod_{i=1}^sM_n\bigl(\FF_{q^{\ell_i}}\bigr).
$$
The twisted skew group codes of $R_G(\mu,\kappa)$ correspond bijectivelly to the
families $(W_i)_{i\le s}$ of subspaces $W_i\subseteq\FF_{q^{\ell_i}}^n$, and the
code $C$ corresponding to $(W_i)_{i\le s}$ satisfies
$$
  \dim_K C=\sum_{i=1}^s\ell_i\dim_{\FF_{q^{\ell_i}}}W_i.
$$
\item Suppose that $k\equiv q\pmod m$. Then $g=m$, $\charac K\nmid m$,
and $\eta=\eta(\mu,\kappa)=\mu^{(q-k)/m}\kappa^{-1}$ is an $m$-th root of unity. If $d$ is
its multiplicative order, then
$$
  R_G(\mu,\kappa)\cong M_n(\FF_{q^d})^{m/d},\qquad
  \sum_Cz^{\dim_KC}=\Bigl(\sum_{j=0}^{n}\binom{n}{j}_{q^d}z^{dj}\Bigr)^{m/d},
$$
where $C$ runs over the twisted skew group codes of $R_G(\mu,\kappa)$. In addition,
two crossed products of $G_{n,m,k}$ for this action are Hamming isometric if
and only if they are isomorphic as rings.
\end{enumerate}
\end{theorem}

\begin{proof}
\begin{enumerate}[(i)]
\item Put $S=S_\mu$ and $R=R_G(\mu,\kappa)$. The automorphism $\gamma$ of $K$
given by $a\mapsto a^q$ generates $\Gal(K/F)$ and has order $n$. The ring
automorphism $\tau$ of $S$ satisfies $\tau(as)=\gamma(a)\tau(s)$ for $a\in K$
and $s\in S$, and $\tau^n=\Id_S$. So $T$ is an $F$-subalgebra of $S$. We show
that the multiplication map $K\otimes_FT\to S$, $a\otimes t\mapsto at$, is
bijective. This is Galois descent for the semilinear action of
$\langle\tau\rangle$ on $S$. We give a proof that also applies when
$S$ has nonzero nilpotent elements.

Suppose first that this map is not injective. Every element of $K\otimes_FT$
can be written as $\sum_ia_i\otimes t_i$ with $F$-linearly independent
$t_i\in T$. So there are $F$-linearly independent $t_1,\dots,t_r\in T$ and
$a_1,\dots,a_r\in K$, not all zero, with $\sum_ia_it_i=0$. Choose such a
relation with $r$ minimal. Then all $a_i$ are nonzero, and we may assume that
$a_1=1$. Applying $\tau$ gives $\sum_i\gamma(a_i)t_i=0$, and subtracting the
first relation gives $\sum_{i\ge2}(\gamma(a_i)-a_i)t_i=0$. By the minimality of
$r$, we get $\gamma(a_i)=a_i$, that is $a_i\in F$, for all $i$. This contradicts
the linear independence of the $t_i$ over $F$.

Next let $s\in S$, and let $c_1,\dots,c_n$ be a basis of $K$ over $F$. For
$1\le l\le n$ put $s_l=\sum_{j=0}^{n-1}\tau^j(c_ls)$. Then $\tau(s_l)=s_l$
because $\tau^n=\Id_S$, so $s_l\in T$, and
$s_l=\sum_{j=0}^{n-1}\gamma^j(c_l)\tau^j(s)$. The matrix
$\bigl(\gamma^j(c_l)\bigr)_{l,j}$ is invertible. Indeed, if
$\sum_jb_j\gamma^j(c_l)=0$ for all $l$ with $b_j\in K$, then the map
$\sum_jb_j\gamma^j$ vanishes on $K$, because it is $F$-linear, and so all $b_j$
are zero by Dedekind's lemma on the independence of characters. Solving the
system $s_l=\sum_j\gamma^j(c_l)\tau^j(s)$ for $\tau^0(s)=s$ shows that $s$ is a
$K$-linear combination of $s_1,\dots,s_n$. So the map is onto. It is a
homomorphism of $K$-algebras because $S$ is commutative. Hence
$\dim_FT=\dim_KS=m$.

Let $B=\bigoplus_{i<n}KX^i$. As $Xa=a^qX$ for $a\in K$ and $X^n=1$, the subring
$B$ is isomorphic to the skew group ring of the cyclic group $\langle x\rangle$
of order $n$, which acts faithfully on $K$. So $B\cong M_n(F)$ by
\cite[Theorem~2.7(3)]{Mont}. The elements of $T$ commute with $S$, because $S$ is
commutative, and with $X$, because $Xt=\tau(t)X=tX$ for $t\in T$. As $R$ is
generated by $S$ and $X$, the subring $T$ is central in $R$. So the map
$B\otimes_FT\to R$, $b\otimes t\mapsto bt$, is a homomorphism of $F$-algebras.
Its image contains $\operatorname{span}_K(T)=S$ and $X$, so it is onto. Both sides have $F$-dimension
$n^2m$, so it is an isomorphism, and
$R\cong M_n(F)\otimes_FT\cong M_n(T)$. The centre of $M_n(T)$ consists of the
scalar matrices over the commutative ring $T$, so $T$ is the centre of $R$.

As in the proof of Theorem~\ref{abelian}, the left ideals of $M_n(T)$
correspond bijectively to the $T$-submodules $W$ of $T^n$, the left ideal
corresponding to $W$ being formed by the matrices whose rows lie in $W$. This
left ideal has $|W|^n$ elements. A code $C$ of $R$ is a $K$-subspace, so
$\dim_KC=\log_{q^n}|C|=\log_q|W|=\dim_FW$.

\item As $\charac K\nmid m$ and $\mu\neq0$, the polynomial $Y^m-\mu$ is
prime to its derivative $mY^{m-1}$. So $\Omega$ has $m$ elements, and $S$ is a
product of fields by the Chinese remainder theorem. Hence $S$ has no nonzero
nilpotent elements, and neither has its subring $T$. A finite commutative ring
without nonzero nilpotent elements is a finite product of finite fields. So
$T\cong\prod_{i=1}^{s'}T_i$ with finite fields $T_i$ containing $F$, and we put
$|T_i|=q^{\ell'_i}$.

We first show that $\pi$ is well defined. Let $\rho\in\Omega$. If
$\rho_1,\rho_2\in\Omega$ satisfy $\rho_1^k=\rho_2^k$, then
$\zeta=\rho_1\rho_2^{-1}$ satisfies $\zeta^m=\zeta^k=1$, so $\zeta=1$ because
$\gcd(k,m)=1$. Next choose an integer $k'\ge1$ with $kk'\equiv1\pmod m$, write
$kk'=1+mv$ with $v\ge0$, and put $\rho'=(\kappa^{-1}\rho^q)^{k'}\mu^{-v}$. As
$\rho^m=\mu$ and $\kappa^{-m}\mu^q=\mu^k$ by \eqref{P}, we get
$$
  \rho'^m=(\kappa^{-m}\mu^q)^{k'}\mu^{-mv}=\mu^{kk'-mv}=\mu,\qquad
  \rho'^k=(\kappa^{-1}\rho^q)(\kappa^{-m}\mu^q)^v\mu^{-kv}=\kappa^{-1}\rho^q .
$$
So $\pi(\rho)=\rho'$ is well defined. If $\pi(\rho_1)=\pi(\rho_2)$, then
$\rho_1^q=\rho_2^q$, and so $\rho_1=\rho_2$ because $q$ is a power of the
characteristic. Hence $\pi$ is a permutation of the finite set $\Omega$.

Let $\Phi(z)=z^q$ for $z\in\overline K$, and let $\mathcal X$ be the set of
homomorphisms of $F$-algebras $T\to\overline K$. For $\chi\in\mathcal X$ also
$\Phi\circ\chi\in\mathcal X$. For $\rho\in\Omega$ let
$\chi_\rho\colon S\to\overline K$ be the homomorphism of $K$-algebras with
$\chi_\rho(Y)=\rho$. By (i), every $\chi\in\mathcal X$ extends uniquely to a
homomorphism of $K$-algebras $S\to\overline K$, which sends $at$ to $a\chi(t)$
for $a\in K$ and $t\in T$. So $\rho\mapsto\chi_\rho|_T$ is a bijection
$\Omega\to\mathcal X$. Let $\rho\in\Omega$, and consider the ring homomorphism
$\chi'=\Phi\circ\chi_\rho\circ\tau^{-1}\colon S\to\overline K$. For $a\in K$ we
have $\tau^{-1}(a)=a^{q^{n-1}}$, so $\chi'(a)=a^{q^n}=a$. Thus $\chi'$ is a
homomorphism of $K$-algebras, and it agrees with $\Phi\circ\chi_\rho$ on $T$. So
$\chi'=\chi_{\rho'}$ with $\rho'=\chi'(Y)$, and applying $\chi'$ to
$\tau(Y)=\kappa Y^k$ gives $\kappa\rho'^k=\Phi(\rho)=\rho^q$. Hence
$\rho'=\pi(\rho)$, and the bijection $\Omega\to\mathcal X$ carries $\pi$ to the
map $\chi\mapsto\Phi\circ\chi$.

The set $\mathcal X$ is the disjoint union of the sets $\mathcal X_i$ of
homomorphisms that factor through the projection $T\to T_i$. Each $\mathcal X_i$ consists of the $\ell'_i$ embeddings of
$T_i$ into $\overline K$ over $F$, composed with the projection.
Their common image is $\FF_{q^{\ell'_i}}$. For $\chi\in\mathcal X_i$ we have
$\Phi^j\circ\chi=\chi$ if and only if $\ell'_i$ divides $j$. So the cycles of the
map $\chi\mapsto\Phi\circ\chi$ are the sets $\mathcal X_i$, and the cycle
lengths of $\pi$ are $\ell'_1,\dots,\ell'_{s'}$. Hence $s'=s$, and after
renumbering $\ell'_i=\ell_i$ for all $i$. By (i),
$R_G(\mu,\kappa)\cong M_n(T)\cong\prod_iM_n(\FF_{q^{\ell_i}})$. A $T$-submodule of
$T^n$ is a family of subspaces $W_i\subseteq\FF_{q^{\ell_i}}^n$, and its
$F$-dimension is $\sum_i\ell_i\dim_{\FF_{q^{\ell_i}}}W_i$. So the last claim follows from (i).

\item Write $k=q+hm$ with $h\in\ZZ$. Then $g=\gcd(m,-hm)=m$. As
$q^n\equiv k^n\equiv1\pmod m$, the integer $m$ divides $q^n-1$, so
$\charac K\nmid m$. The first relation in \eqref{P} gives
$\kappa^m=\mu^{-hm}$, so $\eta=\mu^{-h}\kappa^{-1}$ satisfies
$\eta^m=1$. Let $\rho\in\Omega$. Then
$\pi(\rho)^k=\pi(\rho)^q\pi(\rho)^{hm}=\pi(\rho)^q\mu^h$, so
$\pi(\rho)^q=\eta\rho^q$. Since $z\mapsto z^q$ is an automorphism of $\overline K$,
there is a unique $c\in\overline K$ with $c^q=\eta$. Thus
$\pi(\rho)=c\rho$ and $\operatorname{ord}(c)=\operatorname{ord}(\eta)=d$.
Hence every cycle of $\pi$ has the form $\{\rho,c\rho,\dots,c^{d-1}\rho\}$
and has length $d$, and there are $m/d$ cycles. By (ii),
$R_G(\mu,\kappa)\cong M_n(\FF_{q^d})^{m/d}$, and the codes correspond to the
families $(W_i)_{i\le m/d}$ of subspaces of $\FF_{q^d}^n$, the code of
$(W_i)$ having $K$-dimension $d\sum_i\dim_{\FF_{q^d}}W_i$. As $\FF_{q^d}^n$ has
$\binom{n}{j}_{q^d}$ subspaces of dimension $j$, this gives the formula for
$\sum_Cz^{\dim_KC}$.

For the last claim, let $K^\varepsilon_\alpha G$ and $K^{\varepsilon'}_\alpha G$ be crossed
products of $G=G_{n,m,k}$ for this action. If they are Hamming isometric, then
they are isomorphic. Conversely, suppose that they are isomorphic as rings. By
\cite[Theorem~5.1(i)]{SN26}, they are Hamming isometric to rings $R_G(\mu,\kappa)$
and $R_G(\mu',\kappa')$, and by \cite[Theorem~5.1(iii)]{SN26} their isometry
classes correspond to the orders $d$ and $d'$ of
$\eta(\mu,\kappa)$ and $\eta(\mu',\kappa')$. By what we have
proved, $R_G(\mu,\kappa)$ is a product of $m/d$ simple rings and
$R_G(\mu',\kappa')$ is a product of $m/d'$ simple rings. As these rings are
isomorphic, $d=d'$, and so $K^\varepsilon_\alpha G$ and $K^{\varepsilon'}_\alpha G$ are
Hamming isometric.\qedhere
\end{enumerate}
\end{proof}

\begin{remark}\label{mindimension}
Under the hypotheses of Theorem~\ref{meta}(iii), the possible
$K$-dimensions of the twisted skew group codes of $R_G(\mu,\kappa)$
are exactly
$$
  0,d,2d,\dots,nm.
$$
Indeed, by Theorem~\ref{meta}(iii), the code dimensions are of the form
$$
  d(j_1+\cdots+j_{m/d}),\qquad 0\le j_i\le n,
$$
where the integers $j_i$ can be chosen independently. Their sum takes
every integer value from $0$ to $nm/d$. Thus $d$ is the smallest
positive code dimension.

For the fixed group, field and action, two crossed products are Hamming
isometric if and only if they have the same smallest positive code
dimension. Indeed, a Hamming isometry preserves code dimensions.
Conversely, if the smallest positive code dimensions agree, then the two
crossed products have the same value of $d$ and hence the same matrix
decomposition. They are therefore isomorphic as rings and thus Hamming
isometric by Theorem~\ref{meta}(iii).
\end{remark}

Theorem~\ref{meta}(i) holds in every characteristic. It is the metacyclic analogue of
Theorem~\ref{abelian}, and for $k=1$ and $\kappa=1$ it gives
$T\cong F[Y]/(Y^m-\mu)$. For the action $\alpha_g(a)=a^q$ in
Section~\ref{twofactors}, the map $u_{g^ih^j}\mapsto X^iY^j$
($0\le i<n$, $0\le j<m$) then identifies $R_A(1,\mu)$ with $R_G(\mu,1)$.
By \cite[Theorem~5.1(i)]{SN26}, every crossed product
$K^\varepsilon_\alpha G_{n,m,k}$ for this action is Hamming isometric to
some $R_G(\mu,\kappa)$. By Theorem~\ref{meta}(i), $R_G(\mu,\kappa)$ is simple if and only
if $T$ is a field, that is, for $\charac K\nmid m$, if and only if $\pi$ is a
cycle of length $m$. In Theorem~\ref{meta}(iii), the integer $d$ is the divisor
of $g=m$ attached to the isometry class of $R_G(\mu,\kappa)$ in
\cite[Theorem~5.1(iii)]{SN26}. Thus the Wedderburn decomposition determines
the isometry class. In this case the ring is simple if and only if $d=m$.

Let $p=\charac K$. Since $\alpha_x$ has order $n$ and $\alpha_y=\Id_K$,
we have $\ker\alpha=\langle y\rangle$ of order $m$. As $K$ is a finite
field, it is perfect. The semisimplicity criterion of Aljadeff et al.\
\cite[Theorem~3.3 and Corollary~3.5(3)]{AGR}, stated for perfect fields
in \cite[Theorem~2.1]{GR}, gives
$$
  R_G(\mu,\kappa)\text{ is semisimple}
  \quad\Longleftrightarrow\quad p\nmid|\ker\alpha|
  \quad\Longleftrightarrow\quad p\nmid m.
$$
Thus the hypothesis in Theorem~\ref{meta}(ii) is equivalent to
the semisimplicity of $R_G(\mu,\kappa)$.

The isomorphisms in Theorem~\ref{meta} determine code dimensions.
They need not preserve the homogeneous basis or Hamming weights. The codes
can also be described in a way that keeps track of the weights, as in
Proposition~\ref{metamatrix}(iv). Indeed $R_G(\mu,\kappa)=\bigoplus_{i<n}S_\mu X^i$,
and the argument of Proposition~\ref{metamatrix}(iv) shows that the twisted skew
group codes of $R_G(\mu,\kappa)$ correspond to the $S_\mu$-submodules $V$ of
$S_\mu^n$ such that
$$
  (c_0,\dots,c_{n-1})\in V\ \Longrightarrow\
  \bigl(\tau(c_{n-1}),\tau(c_0),\dots,\tau(c_{n-2})\bigr)\in V,
$$
with $\wt(\sum_ic_iX^i)=\sum_i\wt(c_i)$. By \cite[Theorem~5.1(i)]{SN26}, this
describes the codes of every crossed product of $G_{n,m,k}$ for this action, up
to monomial equivalence.

In the following example, we compare the ring decompositions and the
possible code dimensions for $\kappa=1$ and $\kappa\ne1$ in a group of order $21$.
\par\nopagebreak[4]
\begin{example}\label{frob21}
Let $q=2$, $n=3$, $m=7$ and $k=2$, so that $G_{3,7,2}$ is a Frobenius group of
order $21$ acting on $K=\FF_8$, with $x$ acting by $a\mapsto a^2$ and
$F=\FF_2$. Here $E=12$ and $w=1$, so \eqref{P} reads $\kappa^7=1$ and
$\mu=\kappa^2$, and the two isometry classes are formed by the skew group ring
$R_G(1,1)$ and by the six rings $R_G(\kappa^2,\kappa)$ with $\kappa\neq1$
\cite[Example~5.2]{SN26}. As $k=q$, Theorem~\ref{meta}(iii) applies with
$\eta(\mu,\kappa)=\kappa^{-1}$. So $R_G(1,1)\cong M_3(\FF_2)^7$, and
$R_G(\kappa^2,\kappa)\cong M_3(\FF_{128})$ for $\kappa\neq1$, because $\kappa$
then has order $7$. The first ring has $16^7$ codes, and it has codes of every
$K$-dimension from $0$ to $21$. The second ring has
$2+2(128^2+128+1)=33028$ codes, and its nonzero proper codes have $K$-dimension
$7$ or $14$.
\end{example}

The following example compares the three Hamming isometry classes
for $D_8$ over $\FF_9$. For each dimension, we count the codes and
find the largest minimum distance.
\par\nopagebreak[4]
\begin{example}\label{d8}
Let $q=3$, $n=2$, $m=4$ and $k=3$, so that $G=G_{2,4,3}\cong D_8$ acts on
$K=\FF_9=\FF_3(i)$, where $i^2=-1$, with $x$ acting by $a\mapsto a^3$. Here
$E=6$ and $w=2$, so \eqref{P} reads $\kappa^4=1$ and $\mu=\pm\kappa$, and the
three isometry classes are represented by $R_G(1,1)$, $R_G(1,-1)$ and $R_G(i,i)$
\cite[Example~5.3]{SN26}. As $k=q$, Theorem~\ref{meta}(iii) applies with
$\eta(\mu,\kappa)=\kappa^{-1}$, which has order $1$, $2$ and $4$ for these three
rings. By Remark~\ref{mindimension}, their smallest positive code dimensions
are $1$, $2$ and $4$, respectively. Theorem~\ref{meta}(iii) gives
$$
  R_G(1,1)\cong M_2(\FF_3)^4,\qquad R_G(1,-1)\cong M_2(\FF_9)^2,\qquad
  R_G(i,i)\cong M_2(\FF_{81}).
$$
These rings have $6^4=1296$, $12^2=144$ and $84$ codes, and the numbers of their
codes of each $K$-dimension are the coefficients of $(1+4t+t^2)^4$,
$(1+10t^2+t^4)^2$ and $1+82t^4+t^8$, respectively.

Table~\ref{d8codes} compares the codes of the three rings, which all have length
$8$ over $\FF_9$. We computed their minimum distances using
the program in \ref{gap}. For every $1\le s\le8$, the Singleton
bound $d\le9-s$ is attained by a linear code of length $8$ and dimension $s$
over $\FF_9$, for instance by the code formed by the values at $8$ distinct
elements of $\FF_9$ of the polynomials of degree less than $s$, since a nonzero
such polynomial has fewer than $s$ roots. The skew group ring $R_G(1,1)$ contains
MDS codes for $s\in\{1,3,5,7\}$, among them $128$ codes with parameters
$[8,3,6]$ and $128$ codes with parameters $[8,5,4]$, and for $s\in\{2,4,6\}$ its best
codes miss the Singleton bound by one. The full code has parameters $[8,8,1]$
in every class. The nonzero proper codes of $R_G(1,-1)$ have dimensions $2$, $4$ or $6$.
Those of $R_G(i,i)$ all have dimension $4$. Both rings have fewer codes
than $R_G(1,1)$, and neither improves the best minimum distance at any
given dimension. The same holds in Example~\ref{f9count}.
\end{example}

\begin{table}[!htbp]
\centering
\caption{The codes of $K$-dimension $s$ in Example~\ref{d8}: their number
and the largest minimum distance $d$ with the
number of codes attaining it in parentheses.}\label{d8codes}
\begin{tabular}{cc|cc|cc|cc}
 & & \multicolumn{2}{c|}{$R_G(1,1)$} & \multicolumn{2}{c|}{$R_G(1,-1)$} &
 \multicolumn{2}{c}{$R_G(i,i)$}\\
$s$ & $9-s$ & codes & $d$ & codes & $d$ & codes & $d$\\
\hline
$1$ & $8$ & $16$ & $8\ (16)$ & $0$ & -- & $0$ & --\\
$2$ & $7$ & $100$ & $6\ (80)$ & $20$ & $4\ (20)$ & $0$ & --\\
$3$ & $6$ & $304$ & $6\ (128)$ & $0$ & -- & $0$ & --\\
$4$ & $5$ & $454$ & $4\ (416)$ & $102$ & $4\ (64)$ & $82$ & $4\ (64)$\\
$5$ & $4$ & $304$ & $4\ (128)$ & $0$ & -- & $0$ & --\\
$6$ & $3$ & $100$ & $2\ (100)$ & $20$ & $2\ (20)$ & $0$ & --\\
$7$ & $2$ & $16$ & $2\ (16)$ & $0$ & -- & $0$ & --\\
\end{tabular}
\end{table}

\clearpage
\raggedbottom

\appendix

\section{GAP program}\label{gap}

The following program for GAP~4.14.0 \cite{GAP} enumerates the left ideals in
Examples~\ref{f9count} and~\ref{d8}. The presentation uses the basis $X^iY^j$.
The program uses $Y^jX^i$. Since $X^iY^j=\tau^i(Y^j)X^i$ and $\tau(Y)=\kappa Y^k$,
changing between these bases permutes coordinates and multiplies
them by nonzero scalars, so the Hamming weight stays the same.

The first six arguments of \texttt{ShortCodeStatistics} are
$q,n,m,k,\mu,\kappa$ as in Theorem~\ref{meta}, with $Y^m=\mu$ and
$XYX^{-1}=\kappa Y^k$. The last argument labels the output.
The first two calls use $\kappa=1$ and the abelian notation $R_A(1,\mu)$
of Example~\ref{f9count}. The last three use the metacyclic notation
$R_G(\mu,\kappa)$ of Example~\ref{d8}, with $i=\texttt{Z(9)}^2$.
Each call prints the total number of left ideals and then counts the nonzero
proper ideals by $K$-dimension and minimum distance. Table~\ref{d8codes}
gives the largest such distance in each dimension and its multiplicity for
the three dihedral rings. For a rank-$s$ generator matrix $B$ of a nonzero code of length $L$,
some nonzero codeword vanishes on columns $J$ exactly when $\rank_K B_J<s$. Hence
$$
 d=L-\max\{\,|J|:J\subseteq\{1,\ldots,L\},\ \rank_K B_J<s\,\}.
$$

\begin{lstlisting}
ShortMinimumDistance := function(B)
  local length, dim, size, cols;
  length := Length(B[1]);
  dim := Length(B);
  # A nonzero codeword vanishes on cols precisely when these columns lose rank.
  for size in Reversed([dim..length-1]) do
    for cols in Combinations([1..length], size) do
      if RankMat(List(B, row -> row{cols})) < dim then return length-size; fi;
    od;
  od;
  return length-dim+1;
end;

ShortCodeStatistics := function(q, n, m, k, mu, kappa, label)
  local F, K, basis, length, exponent, block, basisRow, scalar, X, Y,
        i, j, a, t, submodules, B, words, counts, item;
  F := GF(q);
  K := AsField(F, GF(q^n));
  basis := Basis(K);
  length := n*m;
  if not (mu in K and kappa in K) or IsZero(mu) or IsZero(kappa)
     or (k^n-1) mod m <> 0 then Error("Invalid metacyclic parameters"); fi;
  exponent := Sum([0..n-1], h -> q^(n-1-h)*k^h);
  if kappa^m <> mu^(q-k) or kappa^exponent*mu^QuoInt(k^n-1,m) <> One(K)
     then Error("Incompatible power and conjugation relations"); fi;

  # Each K-coordinate occupies n consecutive F-coordinates, indexed from 1.
  block := t -> [n*t+1..n*(t+1)];
  basisRow := function(t, value)
    local row;
    row := ListWithIdenticalEntries(n*length, Zero(F));
    row{block(t)} := Coefficients(basis, value);
    return row;
  end;
  scalar := []; X := []; Y := [];
  for i in [0..n-1] do
    for j in [0..m-1] do
      t := i*m+j;
      for a in BasisVectors(basis) do
        Add(scalar, basisRow(t, Z(q^n)*a));
        # X aY^jX^i = a^q kappa^j Y^(k*j) X^(i+1), with X^n=1.
        Add(X, basisRow(((i+1) mod n)*m+((k*j) mod m),
                        a^q*kappa^j*mu^QuoInt(k*j,m)));
        Add(Y, basisRow(i*m+((j+1) mod m), a*mu^QuoInt(j+1,m)));
      od;
    od;
  od;

  # Simultaneous invariant F-subspaces are exactly the left ideals.
  submodules := MTX.BasesSubmodules(GModuleByMats([scalar,X,Y], F));
  counts := [];
  for B in submodules do
    if Length(B) > 0 and Length(B) < n*length then
      words := List(B, row -> List([0..length-1],
                       t -> LinearCombination(basis, row{block(t)})));
      words := BaseMat(words);
      Add(counts, [Length(words), ShortMinimumDistance(words)]);
    fi;
  od;
  Print(label, ": ", Length(submodules), " left ideals\n");
  for item in Collected(counts) do
    Print("  K-dimension ", item[1][1], ", minimum distance ", item[1][2],
          ": ", item[2], " codes\n");
  od;
end;

Print("GAP ", GAPInfo.Version, "\n");
ShortCodeStatistics(3, 2, 2, 1,  Z(9)^0,  Z(9)^0, "C2 x C2, R_A(1,1)");
ShortCodeStatistics(3, 2, 2, 1, -Z(9)^0,  Z(9)^0, "C2 x C2, R_A(1,-1)");
ShortCodeStatistics(3, 2, 4, 3,  Z(9)^0,  Z(9)^0, "D8, R_G(1,1)");
ShortCodeStatistics(3, 2, 4, 3,  Z(9)^0, -Z(9)^0, "D8, R_G(1,-1)");
ShortCodeStatistics(3, 2, 4, 3,  Z(9)^2,  Z(9)^2, "D8, R_G(i,i)");
\end{lstlisting}


\begin{thebibliography}{99}
\raggedright

\bibitem{AGR}
E.~Aljadeff, Y.~Ginosar, and \'A.~del R\'io,
\emph{Semisimple strongly graded rings}, J.\ Algebra \textbf{256}
(2002), 111--125. 

\bibitem{As}
S.~Assuena,
\emph{Good codes from twisted group algebras},
J.\ Algebra Comb.\ Discrete Struct.\ Appl.\ \textbf{12}(2) (2025),
163--174.


\bibitem{BBCW}
A.~Behajaina, M.~Borello, J.~de~la~Cruz, and W.~Willems,
\emph{Twisted skew $G$-codes},
Des.\ Codes Cryptogr.\ \textbf{92} (2024), 1803--1821.


\bibitem{DuarteD}
A.~Duarte,
\emph{Twisted group algebra of dihedral groups over finite fields},
Finite Fields Appl.\ \textbf{112} (2026), 102792.


\bibitem{DFPM}
A.~Duarte, R.~A.~Ferraz, and C.~Polcino~Milies,
\emph{Twisted group algebras of Abelian groups},
Finite Fields Appl.\ \textbf{95} (2024), 102386.


\bibitem{DPM}
A.~Duarte, A.~Pereira, and C.~Polcino~Milies,
\emph{Crossed product codes},
J.\ Algebra Appl.\ \textbf{23}(8) (2024),~2550045.


\bibitem{DSY}
S.~T.~Dougherty, S.~\c{S}ahinkaya, and B.~Y\i ld\i z,
\emph{Skew $G$-codes},
J.\ Algebra Appl.\ \textbf{22}(2) (2023), 2350056.


\bibitem{EHM}
M.~El~Badry, A.~Haily, and A.~Mounir,
\emph{On LCD skew group codes},
Des.\ Codes Cryptogr.\ \textbf{93} (2025), 1487--1499.


\bibitem{EHMmatrix}
M.~El Badry, A.~Haily, and A.~Mounir,
\emph{Matrix ring structure of some skew group rings},
Comm.\ Algebra \textbf{53}(10) (2025), 4256--4265.


\bibitem{FGL}
N.~Fogarty and H.~Gluesing-Luerssen, \emph{A circulant approach to
skew-constacyclic codes}, Finite Fields Appl.\ \textbf{35} (2015), 92--114.

\bibitem{GAP}
The GAP~Group,
\emph{GAP -- Groups, Algorithms, and Programming, Version 4.14.0},
2024, \href{https://www.gap-system.org}{https://www.gap-system.org}.

\bibitem{GR}
Y.~Ginosar and A.~Rochas~Moreno,
\emph{Crossed products and coding theory},
IEEE~\mbox{Trans.}\ Inform.\ Theory \textbf{65}(10) (2019), 6224--6233.


\bibitem{Hurley}
T.~Hurley,
\emph{Group rings and rings of matrices},
Int.\ J.\ Pure Appl.\ Math.\ \textbf{31}(3) (2006), 319--335. 

\bibitem{Mont}
S.~Montgomery,
\emph{Fixed Rings of Finite Automorphism Groups of Associative Rings},
Lecture Notes in Mathematics, vol.~818,
Springer-Verlag, Berlin, Heidelberg, New York, 1980.


\bibitem{MKON}
L.~Mouatadid, O.~Kabbouch, H.~Ou-azzou, and M.~Najmeddine,
\emph{Metacyclic twisted codes},
Discrete Math.\ \textbf{349} (2026), 115201.


\bibitem{Rei}
I.~Reiner,
\emph{Maximal Orders},
London Mathematical Society Monographs, New Series, vol.~28,
Oxford University Press, Oxford, 2003. 

\bibitem{SN26}
N.~Snanou, \emph{Group cohomology and Hamming isometries of crossed products},
preprint (2026).
\href{https://arxiv.org/abs/2612.25329v1}{arXiv:2612.25329v1}.

\bibitem{SRS}
V.~Shashidhar, B.~S.~Rajan, and B.~A.~Sethuraman,
\emph{Information-lossless space--time block codes from crossed-product algebras},
IEEE~\mbox{Trans.}\ Inform.\ Theory \textbf{52}(9) (2006), 3913--3935.


\bibitem{Ved}
K.~Vedenev, \emph{On codes from split metacyclic groups}, Des.\ Codes Cryptogr.\
\textbf{94} (2026), Article~162.


\end{thebibliography}
\end{document}